\documentclass[12pt]{article}
\usepackage{graphicx} 
\usepackage[margin=2.5cm]{geometry}
\usepackage{amsmath,amsthm,amsfonts,amssymb}
\usepackage[mathscr]{euscript}
\usepackage{amsmath}
\usepackage[table]{xcolor}

\usepackage{graphicx,latexsym}
\usepackage{lscape}
\usepackage{fixmath}
\usepackage{multicol}
\usepackage{graphicx}
\usepackage{caption}
\usepackage{float}
\usepackage{cite}
\usepackage{subfig}
\usepackage{setspace}
\usepackage{xcolor}
\usepackage{multirow}
\usepackage{hhline} 
\usepackage{tikz}
\usetikzlibrary{calc,positioning}
\usepackage[utf8]{inputenc}
\usepackage{gensymb}
\usepackage{setspace}
\usepackage{abstract}
\usepackage{caption}
\newtheorem{theorem}{Theorem}[section]
\newtheorem{lemma}[theorem]{Lemma}
\newtheorem{proposition}[theorem]{Proposition}
\newtheorem{observation}[theorem]{Observation}

\tikzset{
    vertex/.style={
        circle,
        draw=black,
        fill=white,
        line width=0.75pt,
        minimum size=1.7mm,
        inner sep=0pt
    },
    redvertex/.style={
        vertex,
        fill=red
    },
    bluevertex/.style={
        vertex,
        fill=blue!75!black
    },
    edge/.style={
        draw=black,
        line width=0.75pt
    },
    rededge/.style={
        draw=red!75!black,
        line width=0.75pt
    },
    greenedge/.style={
        draw=green!75!black,
        line width=0.75pt
    },
    blueedge/.style={
        draw=blue!65!black,
        line width=0.75pt
    },
    reddash/.style={
        draw=red!75!black,
        line width=0.75pt,
        dash pattern=on 5pt off 3pt
    },
    greendash/.style={
        draw=green!75!black,
        line width=0.75pt,
        dash pattern=on 5pt off 3pt
    },
    bluedash/.style={
        draw=blue!65!black,
        line width=0.75pt,
        dash pattern=on 5pt off 3pt
    },
    blackdash/.style={
        draw=black,
        line width=0.75pt,
        dash pattern=on 5pt off 3pt
    }
}

\begin{document}

\begin{center}
		\textbf{\Large Edge Geodesic Transversal of Cylinder and Toroidal Grids}\\
	\end{center}
	\begin{center}
		\textbf{R. Prabha$^{\text a}$, B. Sandhiya$^{\text a,*}$, Paul Manuel$^{\text b}$}
	\end{center}
	\begin{center}
		\small $^{\text a}$Department of Mathematics, Ethiraj College for Women, Chennai 600 008, India\\
		\small $^{\text b}$Department of Information Science, College of Computing Science and Engineering, Kuwait University, Kuwait\\
	\end{center}
	\begin{center}
		*Corresponding author: sandhiyabasskar14@gmail.com
	\end{center}

\begin{abstract}
Let $G$ be a graph. A geodesic of $G$ is a maximal geodesic if it is not a sub-path of any other geodesic of $G$. The edge geodesic transversal problem seeks a smallest set $S\subseteq E(G)$ that has a nonempty intersection with every maximal geodesic of $G$. The cardinality of a minimum such set is the edge geodesic transversal number, denoted by $gt_e(G)$. In this paper, we introduce the Edge Geodesic Transversal Lemma that yields a lower bound for the edge geodesic transversal number of $G$. We further apply the lemma and solve the edge geodesic transversal problem for cylinder graphs and toroidal grids.
\end{abstract}



\section{Introduction}
Geodesics are among the basic notions in graph theory and are closely related to the metric structure of graphs. Let $G(V,E)$ be a connected graph. A geodesic between two vertices $u,v\in V(G)$ is a shortest $u-v$ path in $G$. Geodesics and their associated parameters have been extensively studied in the literature, with applications to various metric properties, domination, and covering problems.

A related covering problem is the Geodesic Transversal Problem, introduced by Bre\v{s}ar et al. in 2022. The problem concerns finding a set $S$ of vertices of $G$ with minimum cardinality such that every maximal geodesic in $G$ contains at least one vertex of $S$. The set $S$ is known as the geodesic transversal set or the $gt$-set and its cardinality is the $gt$-number of $G$, denoted as $gt(G)$. In \cite{geo.trans} and \cite{geo.trans.net}, bounds for $gt(G)$ were established and the parameter was studied for several graph classes including trees, spread cactus, $r$-dimensional complete binary tree and hexagonal silicate sheets. The computational complexity of the Geodesic Transversal Problem was also shown to be NP-complete. Subsequently, in \cite{lexico} Peterin et al. investigated the problem for the join and lexicographic product of graphs. 

The edge counterpart of the geodesic transversal problem was introduced by Prabha et al. in 2026 \cite{egdepaper}. A set S of edges of $G$ is called an edge geodesic transversal if every maximal geodesic of $G$ contains at least one edge of $S$. An edge geodesic transversal with minimum cardinality is called the edge geodesic transversal set or the $gt_e$-set of $G$ and its cardinality is the $gt_e$-number of $G$, which is denoted as $gt_e(G)$. In \cite{egdepaper}, it was established that $gt_e(G)\geq gt(G)$ and an upper bound for $gt_e(G)$ was obtained in terms of the degrees of the vertices belonging to a $gt$-set of $G$.

In the next section, we recall some definitions and known results used in this paper. In section 3, we study the characteristics of an edge geodesic transversal. In Section 4, we establish the Edge Geodesic Transversal Lemma, which provides a lower bound for $gt_e(G)$ in terms of the edge geodesic transversal numbers of induced subgraphs of $G$. This lemma provides a useful approach for studying the edge geodesic transversal number of graphs through their induced subgraphs. In Sections 5 and 6, we investigate the structure of maximal geodesics in cylinder graph and toroidal grids and further apply the Edge Geodesic Transversal Lemma to determine the $gt_e$-numbers respectively.

\section{Preliminaries}
In \cite{egdepaper}, the authors have computed the $gt_e$-number of some fundamental graphs which are stated below.
\begin{observation}\label{obs2.1}
    The following results hold for standard graph families:
    \begin{itemize}
        \item $gt_e(P_n)=1$
        \item $gt_e(C_n)=\begin{cases}
            2, n \text{ is even.}\\
            3, n \text{ is odd.}            
        \end{cases}$
        \item $gt_e(K_n)=n(n-1)/2$
        \item $gt(K_{1,n})=n-1$
    \end{itemize}

\end{observation}

Let $G$ and $H$ be graphs. The Cartesian product $G\square H$ is the graph with $V(G\square H)=V(G)\times V(H)$, where two vertices $(g,h)$ and $(g',h')$ are adjacent if and only if $gg'\in E(G)$ and $h=h'$ or $g=g'$ and $hh'\in E(H)$. Indeed, every edge of $G\square H$ changes exactly one coordinate. In \cite{distancecartesian}, the authors have shown that for vertices $(g,h),(g'h')\in V(G\square H)$, the distance in the cartesian product is given by $d_{G\square H}\big((g,h),(g'h')\big)=d_G(g,g')+d_H(h,h')$. Consequently, if $G$ and $H$ are connected, then $\operatorname{diam}(G\square H)=\operatorname{diam}G+\operatorname{diam}H$. More generally, for connected graphs $G_1,\ldots,G_k$, $\operatorname{diam}(G_1,\ldots,G_k)=\sum_{i=1}^k\operatorname{diam}(G_i)$. 

We recall the following notion from \cite{geo.pack}. A connected graph $G$ is called a \textit{uniform geodesic graph} if every maximal geodesic $P$ in $G$ is of length $\operatorname{diam}(G)$.
\begin{proposition}\label{uniformgeodesic}
    If $G_1,...,G_r, r\geq 1$, are uniform geodesic graphs, then the product $G_1\square...\square G_r$ is also a uniform geodesic graph\textup{\cite{geo.pack}}.
\end{proposition}

Consider the cartesian product $G\square H$, if $(g,h)\in V(G\square H)$, then the projections $p_G:V(G\square H)\to V(G)$ and $p_H:V(G\square H)\to V(H)$ are defined with $p_G((g,h))=g$ and $p_H((g,h))=h$. Further, if $e=(g,h)(g',h)\in E(G\square H)$, then $p_G(e)=gg'$ and if $e=(g,h)(g,h')\in E(G\square H)$, then $p_H(e)=hh'$ \cite{projections}. 

\begin{proposition}
    Let $P$ be a geodesic in $G\square H$. If $e = (g,h)(g',h)\in E(P)$, then $e$ is
    the unique edge of $P$ with $p_G(e)=gg'$. Moreover, $p_G(P)$ is a geodesic in $G$ \textup{\cite{projections}}.
\end{proposition}

Thus, if $P=(g_0,h_0)\ldots(g_k,h_k)$ is a geodesic in $G\square H$, then its projections $p_G(P)$ and $p_H(P)$ defined as $p_G(P)=g_0\ldots g_k$ and $p_H(P)=h_0\ldots h_k$ are geodesics in $G$ and $H$ respectively. In \cite{geo.pack}, while proving Proposition \ref{uniformgeodesic}, the authors showed that the projections $p_G(P)$ and $p_H(P)$ of a maximal geodesic $P$ in $G\square H$ are maximal geodesics in $G$ and $H$ respectively. We generalize this observation as follows. 
\begin{proposition}\label{proj.maximal}
    If $P$ is a maximal geodesic in $G_1\square \ldots \square G_k, k\geq 1$, then its projections $p_{G_1}(P), \ldots ,p_{G_k}(P)$ are maximal geodesics in $G_1,\ldots,G_k$ respectively.
\end{proposition}

\section{Edge geodesic transversal}
In this section, we establish some basic characterization of the edge geodesic transversal number.

\begin{observation}
    Let $G$ be a connected graph. Then,
    \begin{itemize}
        \item $gt_e(G)=1$ if and only if $G$ is a path graph.
        \item $gt_e(G)=m-1$ if and only if $G$ is a complete graph, where $m$ is the size of $G$.                
    \end{itemize}
    
\end{observation}

\begin{theorem}
    Let $S$ be a set of edges of $G$ such that the deletion of $S$ disconnects $G$ into $l$ components $G_1,...,G_l$. Then $S$ is an edge geodesic transversal of $G$ if and only if no maximal geodesic of $G$ lies in any of the $G_i, i\in [1,\ell]$. 
\end{theorem}
\begin{proof}
    $\Longrightarrow$ Suppose that $S$ is an edge geodesic transversal of $G$. Assume the contrary that some component $G_i$ contains a maximal geodesic $P$ of $G$. Since $G_i$ is a component of $G-S$, no edge of $P$ belongs to $S$, that is, $|E(P)\cap S|=\emptyset$. This contradicts the fact that $S$ is an edge geodesic transversal of $G$. Hence, no maximal geodesic of $G$ lies in any component $G_i$.  \\
    $\Longrightarrow$ Conversely, suppose that $G-S$ has components $G_1,\ldots,G_l$ and no maximal geodesic of $G$ is contained in any $G_i, i\in [1,\ell]$. If on the contrary, $S$ is not an edge geodesic transversal, then there exists some maximal geodesic $P$ in $G$ such that $|E(P)\cap S|=0$. Hence, all the edges of $P$ belongs to $G-S$ and thus lies in some component, say $G_i, i\in [1,\ell]$. This contradicts the hypothesis that no maximal geodesic of $G$ lies in any component of $G-S$. Thus, the set $S$ is an edge geodesic transversal of $G$ and this completes the proof.  
\end{proof}

\begin{figure}[htbp]
\centering
\begin{tikzpicture}[scale=1.25, transform shape]
\begin{scope}
\coordinate (a) at (1.2,2.5);
\coordinate (b) at (2.4,1.8);
\coordinate (c) at (2.4,0.5);
\coordinate (d) at (1.2,-0.2);
\coordinate (e) at (0,0.5);
\coordinate (f) at (0,1.8);
\draw[edge]
    (a)--(b)
    (b)--(c)
    (c)--(d)
    (d)--(e)
    (e)--(f)
    (f)--(a);
    \draw[edge]
    (f)--(b)
    (e)--(c)
    (a)--(e)
    (a)--(c)
    (f)--(d)
    (b)--(d);
    \node[vertex] at (a) {};
\node[vertex] at (b) {};
\node[vertex] at (c) {};
\node[vertex] at (d) {};
\node[vertex] at (e) {};
\node[vertex] at (f) {};
\node at (1.2,-0.65) {\footnotesize (a)};
\end{scope}

\begin{scope}[xshift=4.0cm]
\coordinate (a) at (1.2,2.5);
\coordinate (b) at (2.4,1.8);
\coordinate (c) at (2.4,0.5);
\coordinate (d) at (1.2,-0.2);
\coordinate (e) at (0,0.5);
\coordinate (f) at (0,1.8);
\draw[edge]
    (a)--(b)
    (b)--(c)
    (c)--(d)
    (d)--(e)
    (e)--(f)
    (f)--(a);
\draw[rededge]
    (f)--(b)
    (e)--(c)
    (a)--(e)
    (a)--(c)
    (f)--(d)
    (b)--(d);
\node[vertex] at (a) {};
\node[vertex] at (b) {};
\node[vertex] at (c) {};
\node[vertex] at (d) {};
\node[vertex] at (e) {};
\node[vertex] at (f) {};
\node at (1.2,-0.65) {\footnotesize (b)};
\end{scope}

\begin{scope}[xshift=8.0cm]
\coordinate (a) at (1.2,2.5);
\coordinate (b) at (2.4,1.8);
\coordinate (c) at (2.4,0.5);
\coordinate (d) at (1.2,-0.2);
\coordinate (e) at (0,0.5);
\coordinate (f) at (0,1.8);
\draw[edge]
    (a)--(b)
    (b)--(c)
    (c)--(d)
    (d)--(e)
    (e)--(f)
    (f)--(a);
\node[vertex] at (a) {};
\node[vertex] at (b) {};
\node[vertex] at (c) {};
\node[vertex] at (d) {};
\node[vertex] at (e) {};
\node[vertex] at (f) {};
\node at (1.2,-0.65) {\footnotesize (c)};
\end{scope}
\end{tikzpicture}
\caption{(a) Graph $G$, (b) edge geodesic transversal $S'$(red lines), (c) $G-S$ is connected.}
\label{counter.ex}
 \end{figure}
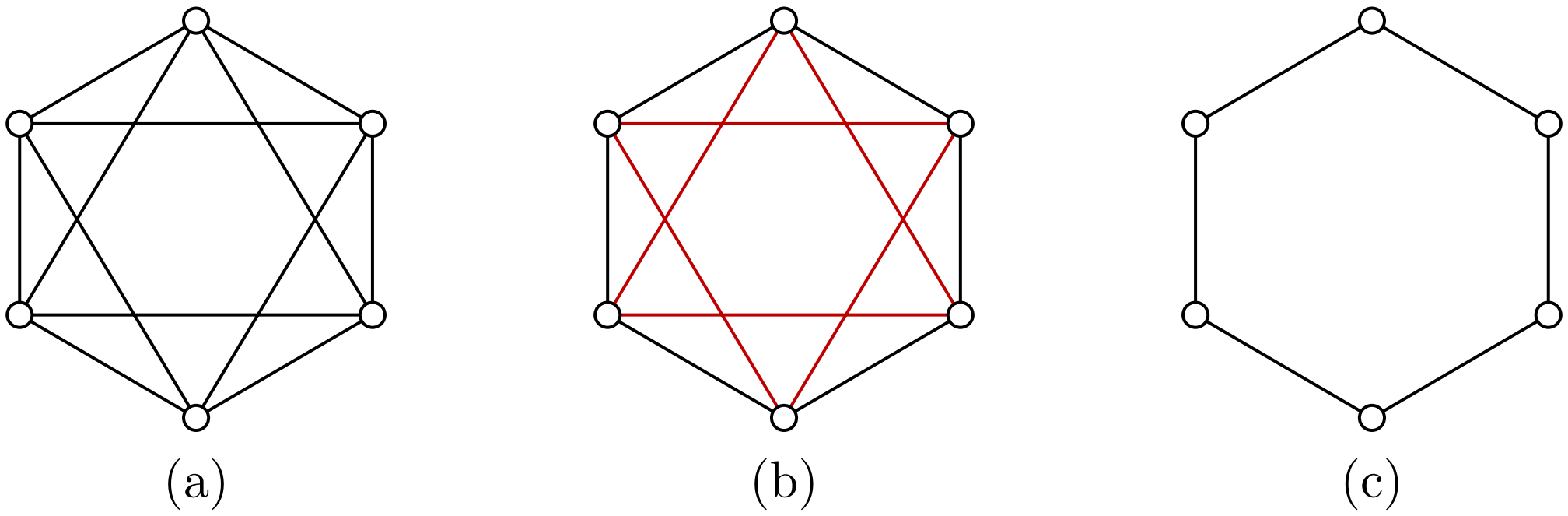

Note that in general an edge geodesic transversal of $G$ need not be an edge cut of $G$ as illustrated in Figure \ref{counter.ex}.

\section{Edge Geodesic Transversal Lemma}
In this section we prove the edge geodesic transversal lemma which states that the $gt_e$-number of an arbitrary graph is bounded below by the sum of $gt_e$-numbers of its induced subgraphs, under certain constraints. 

\begin{lemma}
    Let $G(V,E)$ be a connected graph and $G[V_1],\ldots,G[V_k]$ be its induced subgraphs with edge sets $E_1,\ldots ,E_k$ respectively, such that $E_i\cap E_j=\emptyset,  \forall\, 1\leq i,j\leq k, i\neq j$. Let $S_i$ denote the set of all maximal geodesics of $G([V_i])$ and $S=S_1\cup \ldots \cup S_k$. If no maximal geodesic $P$ of $G$ includes two maximal geodesics of $S$ as its sub-path, then $gt_e(G)\geq gt_e(G[V_1])+\ldots+gt_e(G[V_k])$.  
\end{lemma}
\begin{proof}
    Let $T_i$ be the $gt_e$-set of $G[V_i], 1\leq i\leq k$ and $T=T_1\cup\ldots \cup T_k$. Consider the induced subgraph $G[V\backslash V_1\cup \ldots\cup V_k]$ and let $T'$ be its $gt_e$-set. Denote by $S'$ the set of all maximal geodesics of $G$ that lie entirely in $G[V\backslash V_1\cup \ldots \cup V_k]$. By the hypothesis of our theorem, since no maximal geodesic of $G$ includes two maximal geodesics of $S$ as its sub-path, every maximal geodesic in $S$ will either be a maximal geodesic or a sub-path of a maximal geodesic in $G$. Depending on the set $S'$ being empty or non empty we have the following cases: \\
    Case (i): Every maximal geodesic $P_i\in S$ is a maximal geodesic in $G$. In this case,\\
    (a) If $S'=\emptyset$, then $T$ is a $gt_e$-set of $G$ and $gt_e(G)=gt_e(G[V_1])+\ldots+gt_e(G[V_k])$.\\
    (b) If $S'\neq \emptyset$, then $T\cup T'$ is a $gt_e$-set of $G$ and $gt_e(G)> gt_e(G[V_1])+\ldots+gt_e(G[V_k])$.\\
    Case(ii): There exists at least one maximal geodesic, say $P_j\in S$ which is not maximal in $G$. Clearly, $P_j$ will be a sub-path of some maximal geodesic, say $P$ in $G$. Then the edge $e_i\in T$ that hits $P_j$ will also hit $P$. Further,\\
    (a) If $S'=\emptyset$, then $T$ is a $gt_e$-set of $G$ and $gt_e(G)=gt_e(G[V_1])+\ldots+gt_e(G[V_k])$.\\
    (b) If $S'\neq \emptyset$, then $T\cup T'$ is a $gt_e$-set of $G$ and $gt_e(G)> gt_e(G[V_1])+\ldots+gt_e(G[V_k])$.\\
    Thus, combining the results of the above two cases, we have $gt_e(G)\geq gt_e(G[V_1])+\ldots+gt_e(G[V_k])$. 
\end{proof}

\section{Cylinder graph}
\begin{figure}
    \centering
    \begin{tikzpicture}[scale=1, transform shape]

\foreach \r/\cy in {0/0,1/1.1,2/2.2,3/3.3}
{
    \draw[edge] (3.1,\cy) ellipse
        [x radius=3.1, y radius=0.35];

    \coordinate (c\r-1) at (0,\cy);
    \coordinate (c\r-2) at (0.91,{\cy+0.247});
    \coordinate (c\r-3) at (3.1,{\cy+0.35});
    \coordinate (c\r-4) at (5.29,{\cy+0.247});
    \coordinate (c\r-5) at (6.2,\cy);
    \coordinate (c\r-6) at (4.39,{\cy-0.300});
    \coordinate (c\r-7) at (2.00,{\cy-0.302});
}

\foreach \j in {1,...,7}
{
    \draw[edge]
        (c0-\j)--(c1-\j)
        (c1-\j)--(c2-\j)
        (c2-\j)--(c3-\j);
}

\foreach \r in {0,1,2,3}
{
    \foreach \j in {1,...,7}
    {
        \node[vertex] at (c\r-\j) {};
    }
}

\begin{scope}[xshift=8.2cm]

\foreach \x in {0,...,6}
{
    \foreach \y in {0,...,3}
    {
        \coordinate (g-\x-\y) at (\x,{1.3*\y});
    }
}

\foreach \y in {0,...,3}
{
    \foreach \x in {0,...,5}
    {
        \pgfmathtruncatemacro{\xp}{\x+1}
        \draw[edge] (g-\x-\y)--(g-\xp-\y);
    }
}

\foreach \x in {0,...,6}
{
    \foreach \y in {0,...,2}
    {
        \pgfmathtruncatemacro{\yp}{\y+1}
        \draw[edge] (g-\x-\y)--(g-\x-\yp);
    }
}

\foreach \y in {0,...,3}
{
    \draw[edge] (g-6-\y)--++(0.55,0);
}

\foreach \x in {0,...,6}
{
    \foreach \y in {0,...,3}
    {
        \node[vertex] at (g-\x-\y) {};
    }
}

\foreach \y in {0,...,3}
{
    \node at (7.05,{1.3*\y}) {$\cdots$};
}
\end{scope}
\end{tikzpicture}
\caption{cylindrical and grid representation of $P_4 \square C_7$}
\label{cylinder}
\end{figure}
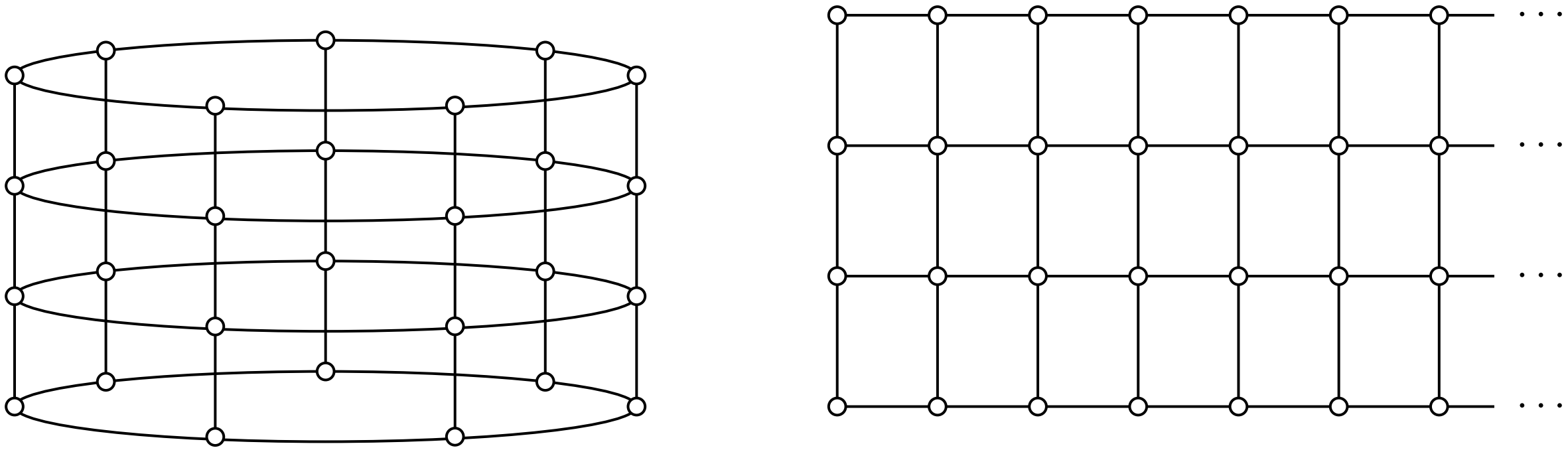

A cylinder graph is defined as the cartesian product $P_r\square C_s$ (refer Figure \ref{cylinder}) of a path $P_r$ and a cycle $C_s$ \cite{hutson.lewis}. Note that the vertex set of $P_r\square C_s$ is given by $V(P_r\square C_s)=\{u_i,v_j:i\in [r]_0,j\in [s]_0\}$, where $[k]_0=\{0,1,...,k-1\}$ and the diameter of $P_r\square C_s=(r-1)+\lfloor\frac{s}{2}\rfloor$.

\begin{theorem}
    If $G=P_r\square C_s$ is a cylinder graph, then $gt_e(G)=s$.
\end{theorem}
\begin{proof}
    Let the $r$ copies of $C_s$ be denoted as $C_s^0,\ldots,C_s^{r-1}$. Every maximal geodesic $P$ in $G$ contains exactly $r-1$ edges whose projection form the path $P_r$. Otherwise the projection $p_{P_r}(P)$ would not be a maximal geodesic of $P_r$ contradicting Proposition \ref{proj.maximal}. Hence, the end vertices of every maximal geodesic in $G$ lie in $C_s^0$ and $C_s^{r-1}$ respectively. Therefore, the set of edges $S'=\{(u_i,v_j)(u_{i+1},v_j):i=0 ,j\in [s]_0\}$ and $S''=\{(u_i,v_j)(u_{i+1},v_j):i=r-2 ,j\in [s]_0\}$ are edge geodesic transversals of $G$, each of cardinality $s$. Consequently, $gt_e(G)\leq s$. 

    We now prove the reverse inequality using the Edge geodesic transversal lemma. Observe that the $s$ copies of $P_r$, say $P_r^0,\ldots,P_r^{s-1}$ are vertex induced subgraphs of $G$. Let $V(P_r^0),\ldots,V(P_r^{s-1})$ and $S_0,\ldots,S_{s-1}$ denote the vertex set and the set of maximal geodesics of $P_r^0,\ldots,P_r^{s-1}$ respectively. We now claim that no maximal geodesic of $G$ contains two maximal geodesics of $S$ where $S=S_0\cup\ldots\cup S_{s-1}$. Suppose on contrary, there exist a maximal geodesic, say $P$ containing two maximal geodesics $P_i,P_j$ from $S_i,S_j$ respectively. Then, the length of the projection $p_{P_r}(P)$ is $2(r-1)>r-1$ and hence $p_{P_r}(P)$ will not be a maximal geodesic of $P_r$ which contradicts Proposition \ref{proj.maximal}. Finally using the edge geodesic transversal lemma, we have $gt_e(G)\geq gt_e(P_r^0)+\ldots+gt_e(P_r^{s-1})=s$. This completes the proof.
\end{proof}

\begin{figure}[h!]
\centering
\begin{tikzpicture}[scale=1.10, transform shape]

\tikzset{
    greenedge/.style={draw=green!75!black, line width=0.75pt},
    brownedge/.style={draw=red!50!black, line width=0.75pt},
    yellowedge/.style={draw=yellow!95!black, line width=0.75pt},
    cyanedge/.style={draw=cyan!75!black, line width=0.75pt},
    magentaedge/.style={draw=magenta, line width=0.75pt},
    orangeedge/.style={draw=orange!70!red, line width=0.75pt}
}

\foreach \x in {0,...,9}{
    \foreach \y in {0,...,6}{
        \coordinate (v\x\y) at ({0.9*\x},{1.1*\y});
    }
}

\foreach \x in {0,...,8}{
    \draw[edge] (v\x6)--(v\the\numexpr\x+1\relax6);
}

\draw[rededge]      (v05)--(v15);
\draw[blueedge]     (v15)--(v25);
\draw[greenedge]    (v25)--(v35);
\draw[brownedge]    (v35)--(v45);
\draw[yellowedge]   (v45)--(v55);
\draw[cyanedge]     (v55)--(v65);
\draw[magentaedge]  (v65)--(v75);
\draw[blueedge]     (v75)--(v85);
\draw[orangeedge]   (v85)--(v95);

\draw[orangeedge]   (v04)--(v14);
\draw[rededge]      (v14)--(v24);
\draw[blueedge]     (v24)--(v34);
\draw[greenedge]    (v34)--(v44);
\draw[brownedge]    (v44)--(v54);
\draw[yellowedge]   (v54)--(v64);
\draw[cyanedge]     (v64)--(v74);
\draw[magentaedge]  (v74)--(v84);
\draw[blueedge]     (v84)--(v94);

\draw[blueedge]     (v03)--(v13);
\draw[orangeedge]   (v13)--(v23);
\draw[rededge]      (v23)--(v33);
\draw[blueedge]     (v33)--(v43);
\draw[greenedge]    (v43)--(v53);
\draw[brownedge]    (v53)--(v63);
\draw[yellowedge]   (v63)--(v73);
\draw[cyanedge]     (v73)--(v83);
\draw[magentaedge]  (v83)--(v93);

\draw[magentaedge]  (v02)--(v12);
\draw[blueedge]     (v12)--(v22);
\draw[orangeedge]   (v22)--(v32);
\draw[rededge]      (v32)--(v42);
\draw[blueedge]     (v42)--(v52);
\draw[greenedge]    (v52)--(v62);
\draw[brownedge]    (v62)--(v72);
\draw[yellowedge]   (v72)--(v82);
\draw[cyanedge]     (v82)--(v92);

\draw[cyanedge]     (v01)--(v11);
\draw[magentaedge]  (v11)--(v21);
\draw[blueedge]     (v21)--(v31);
\draw[orangeedge]   (v31)--(v41);
\draw[rededge]      (v41)--(v51);
\draw[blueedge]     (v51)--(v61);
\draw[greenedge]    (v61)--(v71);
\draw[brownedge]    (v71)--(v81);
\draw[yellowedge]   (v81)--(v91);

\foreach \x in {0,...,8}{
    \draw[edge] (v\x0)--(v\the\numexpr\x+1\relax0);
}

\draw[rededge]      (v06)--(v05);
\draw[orangeedge]   (v05)--(v04);
\draw[blueedge]     (v04)--(v03);
\draw[magentaedge]  (v03)--(v02);
\draw[cyanedge]     (v02)--(v01);
\draw[yellowedge]   (v01)--(v00);

\draw[blueedge]     (v16)--(v15);
\draw[rededge]      (v15)--(v14);
\draw[orangeedge]   (v14)--(v13);
\draw[blueedge]     (v13)--(v12);
\draw[magentaedge]  (v12)--(v11);
\draw[cyanedge]     (v11)--(v10);

\draw[greenedge]    (v26)--(v25);
\draw[blueedge]     (v25)--(v24);
\draw[rededge]      (v24)--(v23);
\draw[orangeedge]   (v23)--(v22);
\draw[blueedge]     (v22)--(v21);
\draw[magentaedge]  (v21)--(v20);

\draw[brownedge]    (v36)--(v35);
\draw[greenedge]    (v35)--(v34);
\draw[blueedge]     (v34)--(v33);
\draw[rededge]      (v33)--(v32);
\draw[orangeedge]   (v32)--(v31);
\draw[blueedge]     (v31)--(v30);

\draw[yellowedge]   (v46)--(v45);
\draw[brownedge]    (v45)--(v44);
\draw[greenedge]    (v44)--(v43);
\draw[blueedge]     (v43)--(v42);
\draw[rededge]      (v42)--(v41);
\draw[orangeedge]   (v41)--(v40);

\draw[cyanedge]     (v56)--(v55);
\draw[yellowedge]   (v55)--(v54);
\draw[brownedge]    (v54)--(v53);
\draw[greenedge]    (v53)--(v52);
\draw[blueedge]     (v52)--(v51);
\draw[rededge]      (v51)--(v50);

\draw[magentaedge]  (v66)--(v65);
\draw[cyanedge]     (v65)--(v64);
\draw[yellowedge]   (v64)--(v63);
\draw[brownedge]    (v63)--(v62);
\draw[greenedge]    (v62)--(v61);
\draw[blueedge]     (v61)--(v60);

\draw[blueedge]     (v76)--(v75);
\draw[magentaedge]  (v75)--(v74);
\draw[cyanedge]     (v74)--(v73);
\draw[yellowedge]   (v73)--(v72);
\draw[brownedge]    (v72)--(v71);
\draw[greenedge]    (v71)--(v70);

\draw[orangeedge]   (v86)--(v85);
\draw[blueedge]     (v85)--(v84);
\draw[magentaedge]  (v84)--(v83);
\draw[cyanedge]     (v83)--(v82);
\draw[yellowedge]   (v82)--(v81);
\draw[brownedge]    (v81)--(v80);

\draw[blackdash] (v96)--(v90);

\foreach \x in {0,...,9}{
    \foreach \y in {0,...,6}{
        \node[vertex] at (v\x\y) {};
    }
}
\node[left] at (v00) [xshift=-0.2cm]{$u_6$};
\node[left] at (v01) [xshift=-0.2cm]{$u_5$};
\node[left] at (v02) [xshift=-0.2cm]{$u_4$};
\node[left] at (v03) [xshift=-0.2cm]{$u_3$};
\node[left] at (v04) [xshift=-0.2cm]{$u_2$};
\node[left] at (v05) [xshift=-0.2cm]{$u_1$};
\node[left] at (v06) [xshift=-0.2cm]{$u_0$};

\node[above] at (v06) [yshift=0.2cm]{$v_0$};
\node[above] at (v16) [yshift=0.2cm]{$v_1$};
\node[above] at (v26) [yshift=0.2cm]{$v_2$};
\node[above] at (v36) [yshift=0.2cm]{$v_3$};
\node[above] at (v46) [yshift=0.2cm]{$v_4$};
\node[above] at (v56) [yshift=0.2cm]{$v_5$};
\node[above] at (v66) [yshift=0.2cm]{$v_6$};
\node[above] at (v76) [yshift=0.2cm]{$v_7$};
\node[above] at (v86) [yshift=0.2cm]{$v_8$};
\end{tikzpicture}
\caption{$P_7\square C_9$ containing nine mutually edge disjoint maximal geodesics}
\label{cylinder_max}
\end{figure}
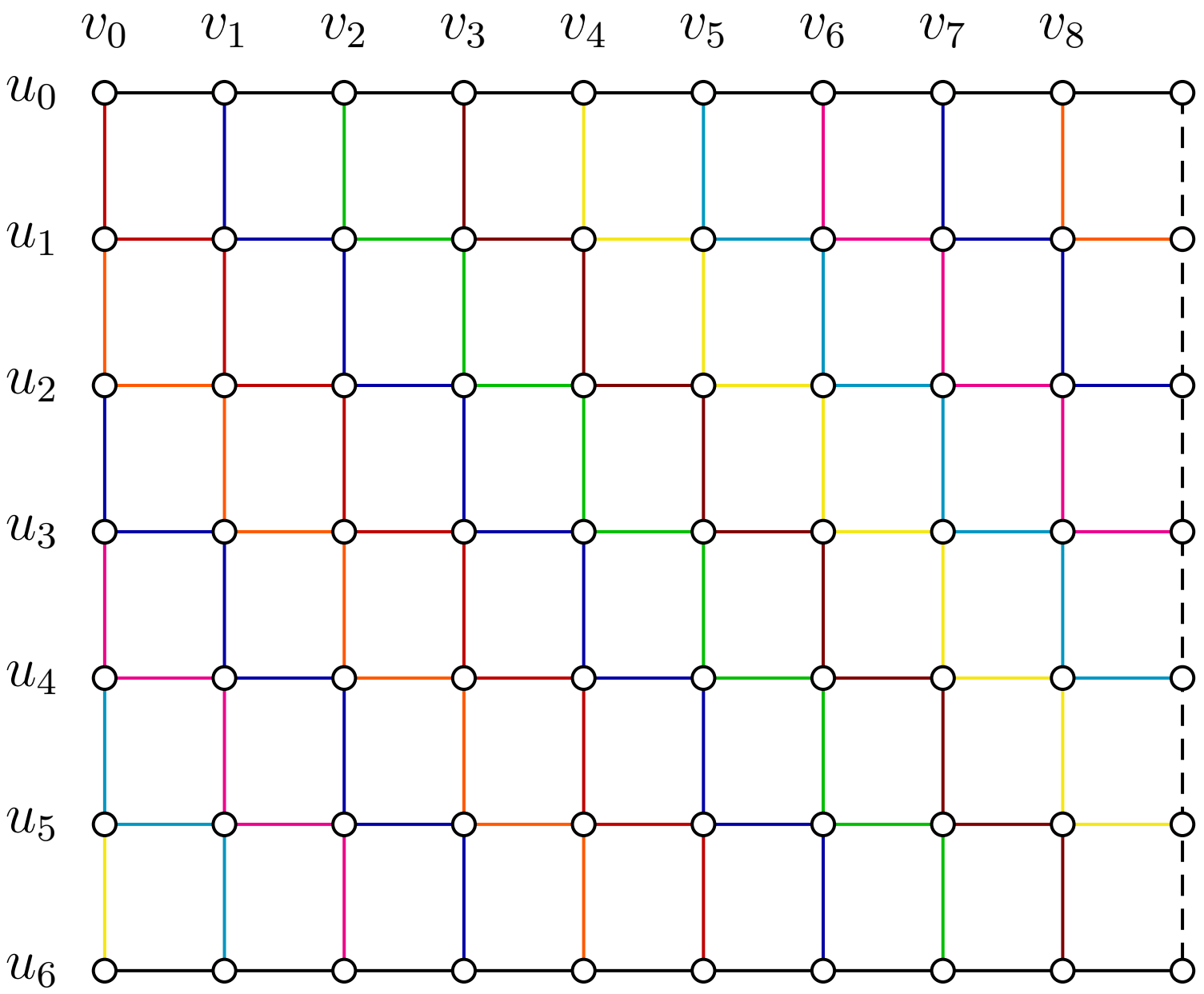

\begin{observation}
    If $G$ is a cylinder graph $P_r\square C_s$, then there exists $s$ mutually edge disjoint maximal geodesics. 
\end{observation}
\begin{proof}
    The $s$ mutually disjoint maximal geodesics can be identified according to the unique pattern depicted in Figure \ref{cylinder_max}.
\end{proof}

\section{Toroidal grid}
The Toroidal grid $C_r\square C_s$ where $r,s\geq 3$ has the vertex set $V(C_r\square C_s)=\{u_i,v_j:i\in[r]_0, j\in [s]_0$, where $[k]_0=\{0,1,\ldots,k-1\}$ \cite{torus}. The diameter of $C_r\square C_s$ is $\lfloor r/2\rfloor + \lfloor s/2\rfloor$. In the following sub-sections, we study the characteristics of maximal geodesics of $C_r\square C_s$ and compute its $gt_e$-number. 
\subsection{Maximal geodesics of $C_r\square C_s$}

\begin{lemma}\label{4.1}
     A geodesic $P$ of $C_r\square C_s$ is a maximal geodesic if and only if $P$ is of length $\lfloor r/2\rfloor + \lfloor s/2\rfloor$.
\end{lemma}
\begin{proof}
    The cycle graph $C_n$ is a uniform geodesic graph and hence by Proposition \ref{uniformgeodesic} $C_r\square C_s$ is a uniform geodesic graph. Further, a geodesic in $C_r\square C_s$ is diametral if and only if it is of length $\lfloor r/2\rfloor + \lfloor s/2\rfloor$. This completes the proof.
\end{proof}

Consider a maximal geodesic $P$ of $C_r\square C_s$, then by Proposition \ref{proj.maximal} its projections $p_{C_r}(P)$ and $p_{C_s}(P)$ are maximal in $C_r$ and $C_s$ respectively. Thus, $\ell\big(p_{C_r}(P)\big)=\lfloor r/2\rfloor$ and $\ell\big(p_{C_s}(P)\big)=\lfloor s/2\rfloor$. The length of a path in any Cartesian product is the sum of the lengths of its projections and hence $\ell(P)=\ell\big(p_{C_r}(P)\big)+\ell\big(p_{C_s}(P)\big)=\lfloor r/2\rfloor + \lfloor s/2\rfloor$.

\begin{figure}[htbp]
    \centering
    \begin{tikzpicture}[scale=1.15, transform shape]

\coordinate (v1) at (0,0);
\coordinate (v2) at (1,0);
\coordinate (v3) at (2,0);
\coordinate (v4) at (4.3,0);
\coordinate (v5) at (5.3,0);
\coordinate (v6) at (6.3,0);
\coordinate (v7) at (7.3,0);
\coordinate (v8) at (9.8,0);
\coordinate (v9) at (10.8,0);

\draw[greenedge]
    (v1) .. controls (2.7,0.75) and (8.1,0.75) .. (v9);

\draw[bluedash] (v3)--(v4);

\draw[rededge]  (v1)--(v2);
\draw[blueedge]  (v2)--(v3);
\draw[blueedge]  (v4)--(v5);
\draw[rededge]  (v5)--(v6);
\draw[greenedge]  (v6)--(v7);
\draw[greendash]  (v7)--(v8);
\draw[greenedge]  (v8)--(v9);
\foreach \v in {v1,v2,v3,v4,v5,v6,v7,v8,v9}{
    \node[vertex] at (\v) {};
}

\node[above] at (v1) {$u_0$};
\node[above] at (v5) {$u_{\frac{r}{2}}$};
\node[above] at (v9) {$u_{r-1}$};

\end{tikzpicture}
    \caption{projections $p_{C_r}(P_1)$ (blue lines) and $p_{C_r}(P_2)$ (green lines) not containing the edge $e'$ or $e''$(red edges)}
    \label{6.2.2}
\end{figure}
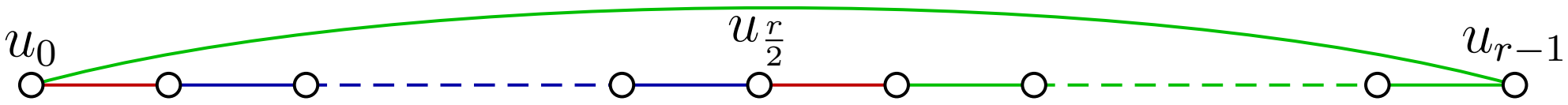

\begin{lemma}\label{6.2}
     If $C_r\square C_s$, where both $r,s$ are even then, every maximal geodesic of $C_r\square C_s$ contains one edge from $S'=\big \{(u_i,v_j)(u_{i+1},v_j):i\in \{0,\frac{r}{2}\},j\in [s]_0\big\}\subseteq E(C_r\square C_s)$ and one edge from $S''=\big\{(u_i,v_j)(u_i,v_{j+1}):i\in [r]_0,j\in\{0,\frac{s}{2} \}\big\}\subseteq E(C_r\square C_s)$.
\end{lemma}
\begin{proof}
    Assume the contrary that $P$, a maximal geodesic in $C_r\square C_s$ satisfies $E(P)\cap S'=\emptyset$. Since $C_r$ is a uniform geodesic graph, every maximal geodesic in $C_r$ is of length $\frac{r}{2}$ and hence contains one of the two diametrically opposite edges $e':u_0u_1$ or $e'':u_{\frac{r}{2}}u_{\frac{r}{2}+1}$. As $P$ contains no edge of $S'$ (refer Figure \ref{6.2.1}), its projection $p_{C_r}(P)$ onto $C_r$ cannot contain the edges $e'$ or $e''$ (refer Figure \ref{6.2.2}). Hence, $\ell\big (p_{C_r}(P)\big )\leq \frac{r}{2}-1<\frac{r}{2}=diam(C_r)$, which contradicts Proposition \ref{proj.maximal}, that is the projections of a maximal geodesic of cartesian product of graphs are maximal geodesics. Similarly, we can show that every maximal geodesic of $C_r\square C_s$ contains one edge of $S''$. 
\end{proof}

\begin{figure}[h!]
    \centering
    \begin{tikzpicture}[scale=1.25, transform shape]

\foreach \i/\x in {
    0/0,1/0.85,2/1.7,3/3.7,4/4.55,
    5/5.4,6/6.25,7/8.25,8/9.1
}{
    \foreach \j/\y in {
        0/4.8,1/4,2/3.2,3/1.2,4/0.4,5/-0.4
    }{
        \coordinate (v\i\j) at (\x,\y);
    }
}

\foreach \i in {0,...,8}{
    \draw[edge]
        (v\i0) .. controls +(0.55,-1.5) and +(0.55,1.5) .. (v\i5);
}

\draw[edge]
    (v01) .. controls (2.2,4.55) and (6.9,4.55) .. (v81);

\draw[edge]
    (v02) .. controls (2.2,3.65) and (6.9,3.65) .. (v82);

\draw[edge]
    (v03) .. controls (2.2,1.65) and (6.9,1.65) .. (v83);

\draw[edge]
    (v05) .. controls (2.2,0.15) and (6.9,0.15) .. (v85);

\draw[edge]
    (v00) .. controls (2.2,5.15) and (6.9,5.15) .. (v80);

\draw[greenedge]
    (v04) .. controls (2.2,0.95) and (6.9,0.95) .. (v84);

\draw[rededge]   (v00)--(v10);
\draw[blueedge]  (v10)--(v20);
\draw[blackdash] (v20)--(v30);
\draw[edge]      (v30)--(v40);
\draw[rededge]   (v40)--(v50);
\draw[edge]      (v50)--(v60);
\draw[blackdash] (v60)--(v70);
\draw[edge]      (v70)--(v80);

\draw[rededge]   (v01)--(v11);
\draw[edge]      (v11)--(v21);
\draw[blackdash] (v21)--(v31);
\draw[edge]      (v31)--(v41);
\draw[rededge]   (v41)--(v51);
\draw[greenedge] (v51)--(v61);
\draw[blackdash]      (v61)--(v71);
\draw[edge] (v71)--(v81);

\draw[rededge]   (v02)--(v12);
\draw[edge]      (v12)--(v22);
\draw[bluedash]  (v22)--(v32);
\draw[edge]      (v32)--(v42);
\draw[rededge]   (v42)--(v52);
\draw[edge]      (v52)--(v62);
\draw[greendash] (v62)--(v72);
\draw[edge]      (v72)--(v82);

\draw[rededge]   (v03)--(v13);
\draw[edge]      (v13)--(v23);
\draw[blackdash] (v23)--(v33);
\draw[edge]      (v33)--(v43);
\draw[rededge]   (v43)--(v53);
\draw[edge]      (v53)--(v63);
\draw[blackdash] (v63)--(v73);
\draw[greenedge] (v73)--(v83);

\draw[rededge] (v04)--(v14);
\draw[edge]   (v14)--(v24);
\draw[blackdash] (v24)--(v34);
\draw[blueedge]      (v34)--(v44);
\draw[rededge]  (v44)--(v54);
\draw[edge]   (v54)--(v64);
\draw[blackdash] (v64)--(v74);
\draw[edge]      (v74)--(v84);

\draw[rededge]   (v05)--(v15);
\draw[edge]      (v15)--(v25);
\draw[blackdash] (v25)--(v35);
\draw[edge]      (v35)--(v45);
\draw[rededge]   (v45)--(v55);
\draw[edge]      (v55)--(v65);
\draw[blackdash] (v65)--(v75);
\draw[edge]      (v75)--(v85);

\draw[edge]      (v00)--(v01);
\draw[edge]      (v01)--(v02);
\draw[blackdash] (v02)--(v03);
\draw[edge]      (v03)--(v04);
\draw[edge]      (v04)--(v05);

\draw[edge]      (v10)--(v11);
\draw[edge]      (v11)--(v12);
\draw[blackdash] (v12)--(v13);
\draw[edge]      (v13)--(v14);
\draw[edge]      (v14)--(v15);

\draw[blueedge]  (v20)--(v21);
\draw[blueedge]  (v21)--(v22);
\draw[blackdash] (v22)--(v23);
\draw[edge]      (v23)--(v24);
\draw[edge]      (v24)--(v25);

\draw[edge]      (v30)--(v31);
\draw[edge]      (v31)--(v32);
\draw[blueedge]  (v32)--(v33);
\draw[blueedge]  (v33)--(v34);
\draw[edge]      (v34)--(v35);

\draw[edge]      (v40)--(v41);
\draw[edge]      (v41)--(v42);
\draw[blackdash] (v42)--(v43);
\draw[edge]      (v43)--(v44);
\draw[edge]      (v44)--(v45);

\draw[greenedge] (v50)--(v51);
\draw[edge]      (v51)--(v52);
\draw[blackdash] (v52)--(v53);
\draw[edge]      (v53)--(v54);
\draw[edge]      (v54)--(v55);

\draw[edge]      (v60)--(v61);
\draw[greenedge] (v61)--(v62);
\draw[blackdash] (v62)--(v63);
\draw[edge]      (v63)--(v64);
\draw[edge]      (v64)--(v65);

\draw[edge]      (v70)--(v71);
\draw[edge]      (v71)--(v72);
\draw[greenedge] (v72)--(v73);
\draw[edge]      (v73)--(v74);
\draw[edge]      (v74)--(v75);

\draw[edge]      (v80)--(v81);
\draw[edge]      (v81)--(v82);
\draw[blackdash] (v82)--(v83);
\draw[greenedge] (v83)--(v84);
\draw[edge]      (v84)--(v85);

\foreach \i in {0,...,8}{
    \foreach \j in {0,...,5}{
        \node[vertex] at (v\i\j) {};
    }
}

\node[left]  at (v00) {$v_0$};
\node[left]  at (v05) {$v_{s-1}$};

\node[above] at (v00) [yshift=0.35cm] {$u_0$};
\node[above] at (v40) [yshift=0.35cm] {$u_{\frac{r}{2}}$};
\node[above] at (v80) [yshift=0.35cm] {$u_{r-1}$};

\end{tikzpicture}
    \caption{geodesics $P_1$ (blue lines) and $P_2$ (green lines) not containing edges of $S'$}
    \label{6.2.1}
\end{figure}
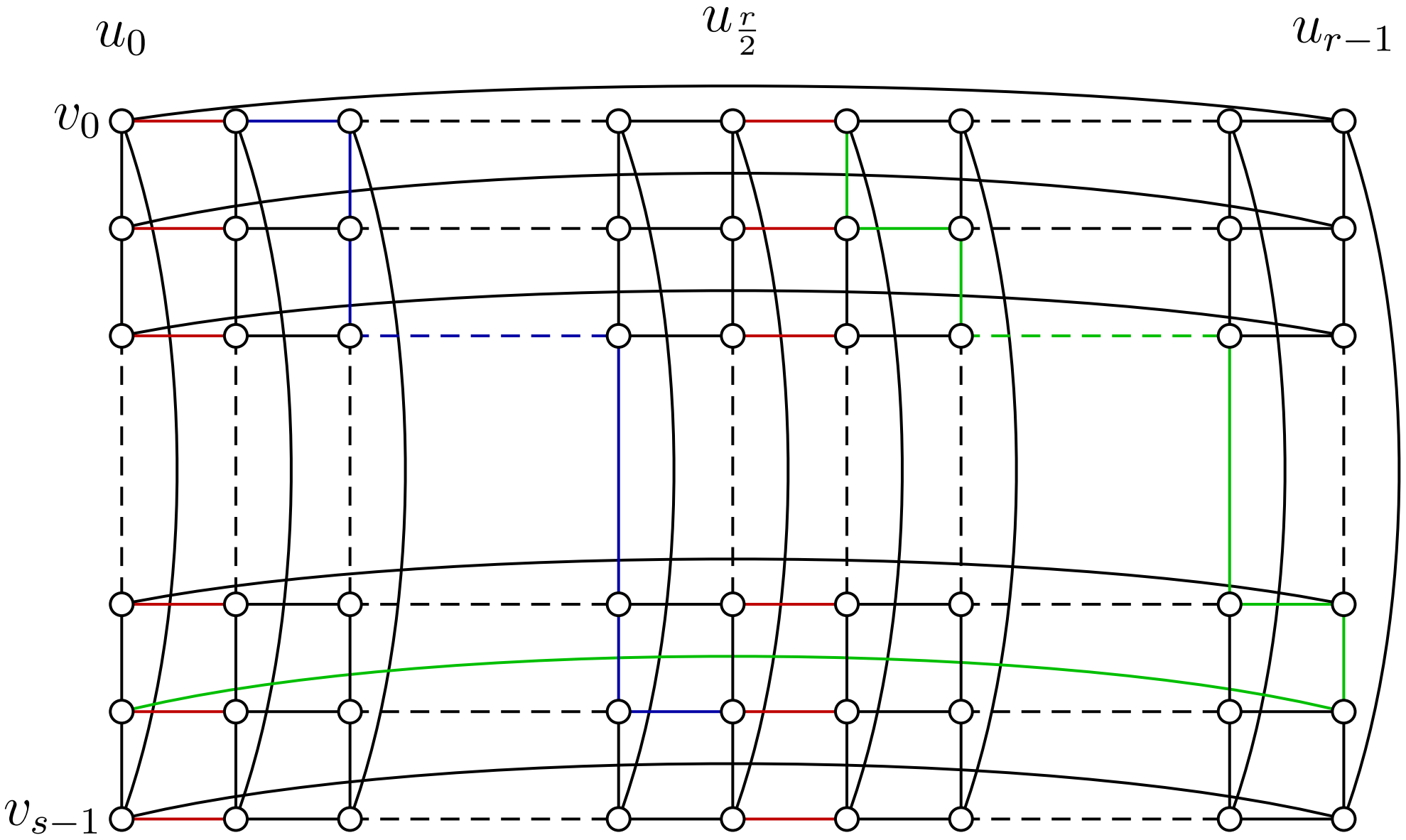

\begin{lemma}\label{6.3}
    If $C_r\square C_s$, where both $r,s$ are odd then, every maximal geodesic of $C_r\square C_s$ contains one edge from $S'=\big\{(u_i,v_j)(u_{i+1},v_j):i\in \{0,\lfloor\frac{r}{2}\rfloor,r-1\},j\in [s]_0\}\big\}\subseteq E(C_r\square C_s)$ and one edge from $S''=\big \{(u_i,v_j)(u_i,v_{j+1}):i\in [r]_0,j\in\{0,\lfloor\frac{s}{2}\rfloor,s-1 \}\big\}\subseteq E(C_r\square C_s)$.
\end{lemma}
\begin{proof}
    Assume the contrary that $P$, a maximal geodesic in $C_r\square C_s$ satisfies $E(P)\cap S'=\emptyset$. Since $C_r$ is a uniform geodesic graph, every maximal geodesic in $C_r$ is of length $\lfloor\frac{r}{2}\rfloor$ and hence contains at least one of the edges from $\{e':u_0u_1, e'': u_{\lfloor \frac{r}{2}\rfloor}u_{\lfloor\frac{r}{2}\rfloor+1}, e''':u_{r-1}u_0\}$. Here, $e''$ is diametrically opposite to both $e'$ and $e'''$. As $P$ contains no edge of $S'$, its projection $p_{C_r}(P)$ onto $C_r$ cannot contain the edges $e',e''$ or $e'''$. Hence, $\ell\big (p_{C_r}(P)\big )\leq \frac{r}{2}-1<\frac{r}{2}=diam(C_r)$, which contradicts Proposition \ref{proj.maximal}, that is the projections of a maximal geodesic of cartesian product of graphs are maximal geodesics. Similarly, we can show that every maximal geodesic of $C_r\square C_s$ contains one edge of $S''$. 
\end{proof}

\begin{lemma}\label{6.4}
    If $C_r\square C_s$, where $r$ is even and $s$ is odd then, every maximal geodesic of $C_r\square C_s$ contains one edge from $S'=\big\{(u_i,v_j)(u_{i+1},v_j):i\in \{0,\frac{r}{2}\},j\in [s]_0\}\big\}\subseteq E(C_r\square C_s)$ and one edge from $S''=\big\{(u_i,v_j)(u_i,v_{j+1}):i\in [r]_0,j\in\{0,\lfloor\frac{s}{2}\rfloor,s-1 \}\big\}\subseteq E(C_r\square C_s)$.
\end{lemma}
\begin{proof}
    The proof is similar to the proof of Lemma \ref{6.2} and \ref{6.3}.
\end{proof}

\subsection{$gt_e$-number of $C_r\square C_s$}
\begin{theorem}\label{main}
    Let $C_r\square C_s$ be a $2$-dimensional toroidal grid, then $gt_e(C_r\square C_s)\geq min(s.gt_e(C_r)\\,r.gt_e(C_s))$.
\end{theorem}
\begin{proof}
   Let $V(C_s^1),\ldots ,V(C_s^r)$ denote the vertex sets of the $r$ copies of $C_s$ in $C_r\square C_s$. The corresponding induced subgraphs of $C_r\square C_s$ are denoted by $G[V(C_s^1)],\ldots,G[V(C_s^r)]$ and the set of all maximal geodesics in each $G[V(C_s^i)]$ is denoted as $S_i, 1\leq i\leq r$. Let $S=S_1\cup \ldots \cup S_r$. We claim that no maximal geodesic in $C_r\square C_s$ contains two maximal geodesics of $S$ as its sub-path. Assume the contrary that $P$ is a maximal geodesic of $C_r\square C_s$ containing two maximal geodesics, say $P_i$ and $P_j$ from $S_i$ and $S_j, 1\leq i,j\leq r, i\neq j$ respectively. By Lemma \ref{proj.maximal}, the projection $p_{C_s}(P)$ is a maximal geodesic in $C_s$. But then, $\ell(p_{C_s}(P))=\ell(p_{C_s}(P_i))+\ell(p_{C_s}(P_j))=\lfloor s/2\rfloor+\lfloor s/2\rfloor>diam(C_s)$, which contradicts that $p_{C_s}(P)$ is a maximal geodesic. Similarly, we can show that no maximal geodesic of $C_r\square C_s$ contains two maximal geodesics belonging to the same $S_i$. Hence, by the Edge geodesic transversal lemma, $gt_e(C_r\square C_s)\geq gt_e(G[V(C_s^1)])+\ldots+gt_e(G[V(C_s^r)])=r.gt_e(C_s)$. Analogously, we can prove that $gt_e(C_r\square C_s)\geq gt_e(G[V(C_r^1)])+\ldots+gt_e(G[V(C_r^s)])=s.gt_e(C_r)$, considering the $s$ copies of $C_r$ as induced subgraphs of $C_r\square C_s$. Combining the two bounds obtained above, we have $gt_e(C_r\square C_s)\geq min(s.gt_e(C_r),r.gt_e(C_s))$.
\end{proof}
\begin{theorem}
    If $C_r\square C_s$ is a $2$-dimensional toroidal grid graph, then \[
gt_e(C_r\square C_s)=
\begin{cases}
\text{$2r$}, & \text{if $r\leq s$ and $r$,$s$ are even} \\
\text{$3r$}, & \text{if $r\leq s$ and $r$,$s$ are odd} \\
\text{$min(2s,3r)$}, & \text{if $r$ is even and $s$ is odd}. \\
\end{cases}
\]
\end{theorem}
\begin{proof}
    Recall that $gt_e(C_n)=2$ for even $n$ or $gt_e(C_n)=3$ for odd $n$, refer Observation \ref{obs2.1}. Depending on whether $r,s$ is even or odd we have the following cases:\\
     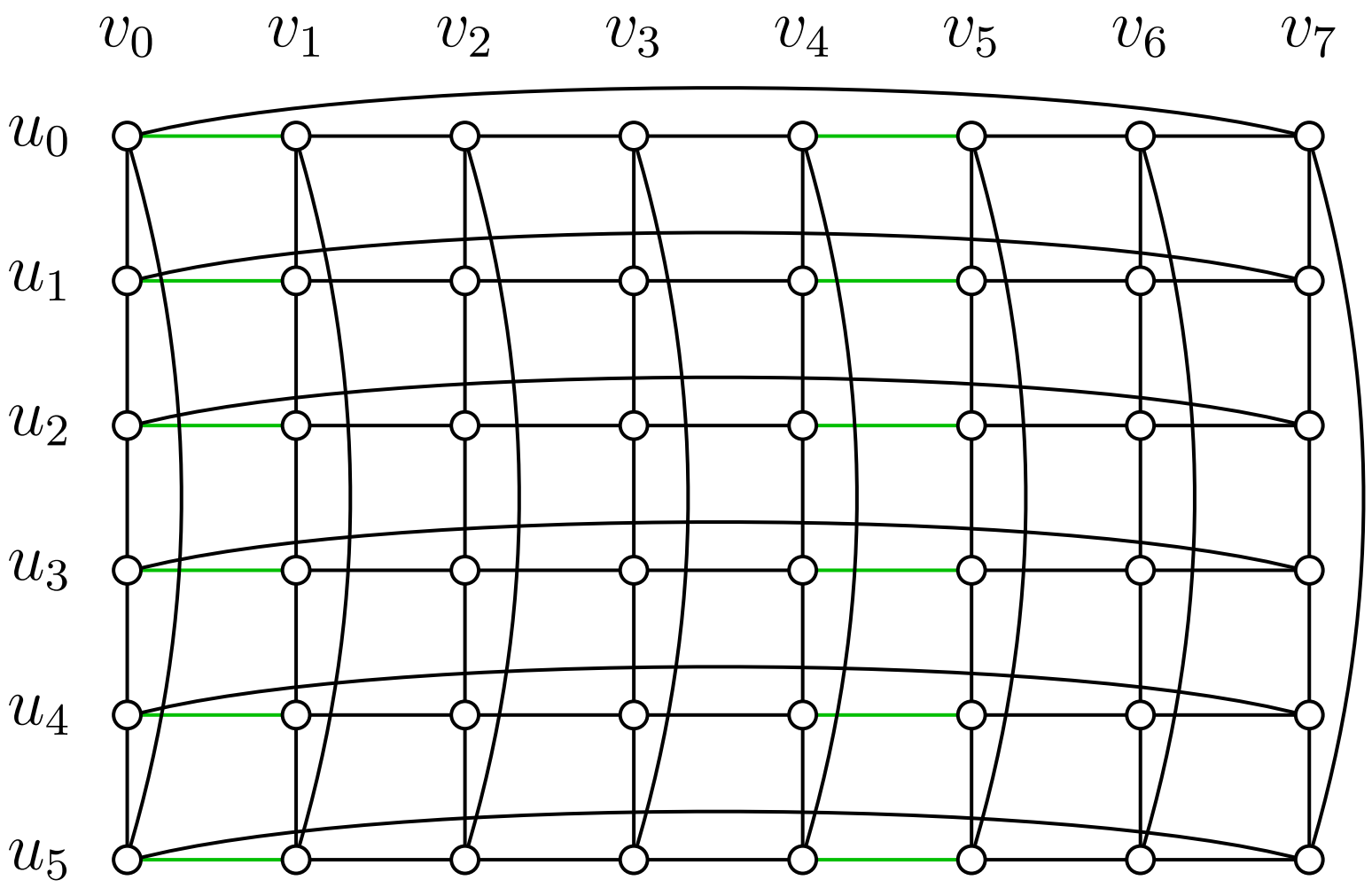
\begin{figure}[h!]
    \centering
    \begin{tikzpicture}[scale=1.2, transform shape]

\foreach \i in {0,...,7}{
    \foreach \j in {0,...,5}{
        \coordinate (v\i\j) at ({1.05*\i},{0.9*(5-\j)});
    }
}

\foreach \j in {0,...,5}{
    \draw[greenedge] (v0\j)--(v1\j);
}
\foreach \j in {0,...,5}{
    \draw[edge] (v1\j)--(v2\j);
}
\foreach \j in {0,...,5}{
    \draw[edge] (v2\j)--(v3\j);
}
\foreach \j in {0,...,5}{
    \draw[edge] (v3\j)--(v4\j);
}
\foreach \j in {0,...,5}{
    \draw[greenedge] (v4\j)--(v5\j);
}
\foreach \j in {0,...,5}{
    \draw[edge] (v5\j)--(v6\j);
}
\foreach \j in {0,...,5}{
    \draw[edge] (v6\j)--(v7\j);
}

\foreach \i in {0,...,7}{
    \draw[edge] (v\i0) to (v\i1);
}
\foreach \i in {0,...,7}{
    \draw[edge] (v\i1) to (v\i2);
}\foreach \i in {0,...,7}{
    \draw[edge] (v\i2) to (v\i3);
}\foreach \i in {0,...,7}{
    \draw[edge] (v\i3) to (v\i4);
}
\foreach \i in {0,...,7}{
    \draw[edge] (v\i4) to (v\i5);
}
\foreach \j in {0,...,5}{
    \draw[edge]
    ([xshift=-1pt]v7\j)
    .. controls +(-1.5,0.4) and +(1.5,0.4) ..
    ([xshift=1pt]v0\j);
}
\foreach \i in {0,...,7}{
    \draw[edge]
    ([yshift=-0.50pt]v\i0)
    .. controls +(0.45,-1.5) and +(0.45,1.5) ..
    ([yshift=0.50pt]v\i5);
}
\foreach \i in {0,...,7}{
    \foreach \j in {0,...,5}{
        \node[vertex] at (v\i\j) {};
    }
}
\node[left]  at (v00) [xshift=-0.2cm]{$u_0$};
\node[left]  at (v01) [xshift=-0.2cm]{$u_1$};
\node[left]  at (v02) [xshift=-0.2cm]{$u_2$};
\node[left]  at (v03) [xshift=-0.2cm]{$u_3$};
\node[left]  at (v04) [xshift=-0.2cm]{$u_4$};
\node[left]  at (v05) [xshift=-0.2cm]{$u_5$};

\node[above]  at (v00) [yshift=0.35cm]{$v_0$};
\node[above]  at (v10) [yshift=0.35cm]{$v_1$};
\node[above]  at (v20) [yshift=0.35cm]{$v_2$};
\node[above]  at (v30) [yshift=0.35cm]{$v_3$};
\node[above]  at (v40) [yshift=0.35cm]{$v_4$};
\node[above]  at (v50) [yshift=0.35cm]{$v_5$};
\node[above]  at (v60) [yshift=0.35cm]{$v_6$};
\node[above]  at (v70) [yshift=0.35cm]{$v_7$};

\end{tikzpicture}
    \caption{An $gt_e$-set of $C_6\square C_8$}
    \label{even}
\end{figure}

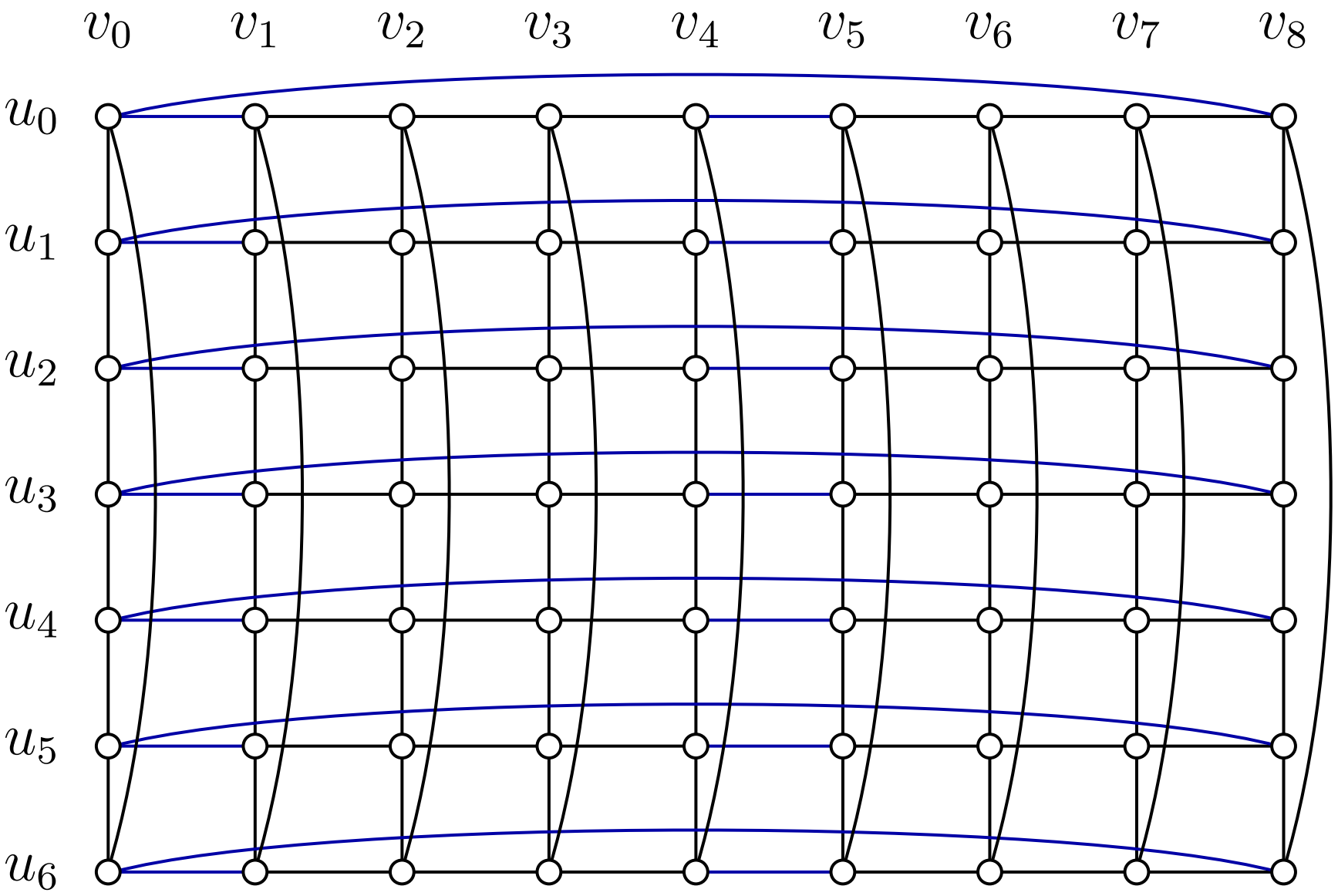
\begin{figure}[h!]
    \centering
    \begin{tikzpicture}[scale=1.2, transform shape]

\foreach \i in {0,...,8}{
    \foreach \j in {0,...,6}{
        \coordinate (v\i\j) at ({1.05*\i},{0.9*(5-\j)});
    }
}

\foreach \j in {0,...,6}{
    \draw[blueedge] (v0\j)--(v1\j);
}
\foreach \j in {0,...,6}{
    \draw[edge] (v1\j)--(v2\j);
}
\foreach \j in {0,...,6}{
    \draw[edge] (v2\j)--(v3\j);
}
\foreach \j in {0,...,6}{
    \draw[edge] (v3\j)--(v4\j);
}
\foreach \j in {0,...,6}{
    \draw[blueedge] (v4\j)--(v5\j);
}
\foreach \j in {0,...,6}{
    \draw[edge] (v5\j)--(v6\j);
}
\foreach \j in {0,...,6}{
    \draw[edge] (v6\j)--(v7\j);
}
\foreach \j in {0,...,6}{
    \draw[edge] (v7\j)--(v8\j);
}

\foreach \i in {0,...,8}{
    \draw[edge] (v\i0) to (v\i1);
}
\foreach \i in {0,...,8}{
    \draw[edge] (v\i1) to (v\i2);
}\foreach \i in {0,...,8}{
    \draw[edge] (v\i2) to (v\i3);
}\foreach \i in {0,...,8}{
    \draw[edge] (v\i3) to (v\i4);
}
\foreach \i in {0,...,8}{
    \draw[edge] (v\i4) to (v\i5);
}
\foreach \i in {0,...,8}{
    \draw[edge] (v\i5) to (v\i6);
}
\foreach \j in {0,...,6}{
    \draw[blueedge]
    ([xshift=-1pt]v8\j)
    .. controls +(-1.5,0.4) and +(1.5,0.4) ..
    ([xshift=1pt]v0\j);
}
\foreach \i in {0,...,8}{
    \draw[edge]
    ([yshift=-0.50pt]v\i0)
    .. controls +(0.45,-1.5) and +(0.45,1.5) ..
    ([yshift=0.50pt]v\i6);
}
\foreach \i in {0,...,8}{
    \foreach \j in {0,...,6}{
        \node[vertex] at (v\i\j) {};
    }
}
\node[left]  at (v00) [xshift=-0.2cm]{$u_0$};
\node[left]  at (v01) [xshift=-0.2cm]{$u_1$};
\node[left]  at (v02) [xshift=-0.2cm]{$u_2$};
\node[left]  at (v03) [xshift=-0.2cm]{$u_3$};
\node[left]  at (v04) [xshift=-0.2cm]{$u_4$};
\node[left]  at (v05) [xshift=-0.2cm]{$u_5$};
\node[left]  at (v06) [xshift=-0.2cm]{$u_6$};

\node[above]  at (v00) [yshift=0.35cm]{$v_0$};
\node[above]  at (v10) [yshift=0.35cm]{$v_1$};
\node[above]  at (v20) [yshift=0.35cm]{$v_2$};
\node[above]  at (v30) [yshift=0.35cm]{$v_3$};
\node[above]  at (v40) [yshift=0.35cm]{$v_4$};
\node[above]  at (v50) [yshift=0.35cm]{$v_5$};
\node[above]  at (v60) [yshift=0.35cm]{$v_6$};
\node[above]  at (v70) [yshift=0.35cm]{$v_7$};
\node[above]  at (v80) [yshift=0.35cm]{$v_8$};

\end{tikzpicture}
    \caption{An $gt_e$-set of $C_7\square C_9$}
    \label{odd}
\end{figure}

\begin{figure}[h!]
    \centering
    \begin{tikzpicture}[scale=1.2, transform shape]

\foreach \i in {0,...,6}{
    \foreach \j in {0,...,3}{
        \coordinate (v\i\j) at ({1.05*\i},{0.9*(5-\j)});
    }
}

\foreach \j in {0,...,3}{
    \draw[rededge] (v0\j)--(v1\j);
}
\foreach \j in {0,...,3}{
    \draw[edge] (v1\j)--(v2\j);
}
\foreach \j in {0,...,3}{
    \draw[edge] (v2\j)--(v3\j);
}
\foreach \j in {0,...,3}{
    \draw[rededge] (v3\j)--(v4\j);
}
\foreach \j in {0,...,3}{
    \draw[edge] (v4\j)--(v5\j);
}
\foreach \j in {0,...,3}{
    \draw[edge] (v5\j)--(v6\j);
}
\foreach \i in {0,...,6}{
    \draw[edge] (v\i0) to (v\i1);
}
\foreach \i in {0,...,6}{
    \draw[edge] (v\i1) to (v\i2);
}\foreach \i in {0,...,6}{
    \draw[edge] (v\i2) to (v\i3);
}

\foreach \j in {0,...,3}{
    \draw[rededge]
    ([xshift=-1pt]v6\j)
    .. controls +(-1.5,0.4) and +(1.5,0.4) ..
    ([xshift=1pt]v0\j);
}
\foreach \i in {0,...,6}{
    \draw[edge]
    ([yshift=-0.50pt]v\i0)
    .. controls +(0.35,-1) and +(0.35,1) ..
    ([yshift=0.50pt]v\i3);
}
\foreach \i in {0,...,6}{
    \foreach \j in {0,...,3}{
        \node[vertex] at (v\i\j) {};
    }
}
\node[left]  at (v00) [xshift=-0.2cm]{$u_0$};
\node[left]  at (v01) [xshift=-0.2cm]{$u_1$};
\node[left]  at (v02) [xshift=-0.2cm]{$u_2$};
\node[left]  at (v03) [xshift=-0.2cm]{$u_3$};

\node[above]  at (v00) [yshift=0.35cm]{$v_0$};
\node[above]  at (v10) [yshift=0.35cm]{$v_1$};
\node[above]  at (v20) [yshift=0.35cm]{$v_2$};
\node[above]  at (v30) [yshift=0.35cm]{$v_3$};
\node[above]  at (v40) [yshift=0.35cm]{$v_4$};
\node[above]  at (v50) [yshift=0.35cm]{$v_5$};
\node[above]  at (v60) [yshift=0.35cm]{$v_6$};

\end{tikzpicture}

    \caption{An $gt_e$-set of $C_4\square C_7$}
    \label{even.odd}
\end{figure}
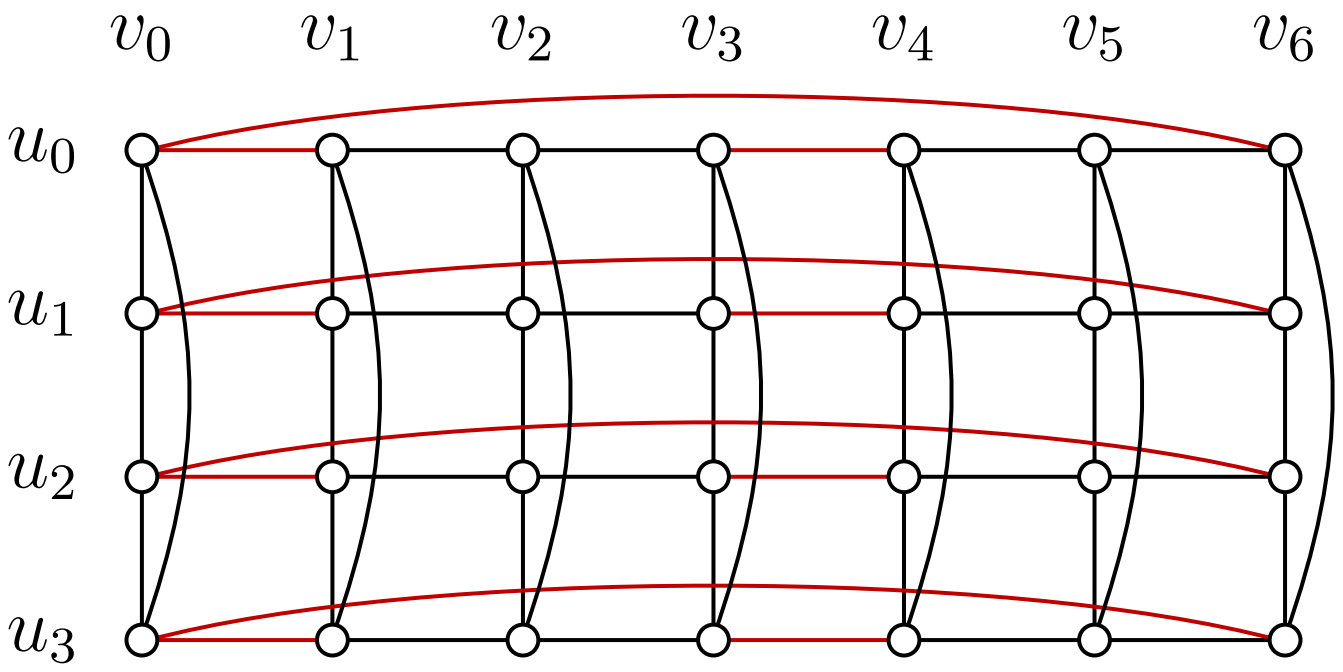

    Case (i): $r\leq s$ and both $r,s$ are even. By Theorem \ref{main}, $gt_e(C_r\square C_s)\geq min(2s,2r)=2r$ and Lemma \ref{6.2}, shows that the set $S''=\{(u_i,v_j)(u_i,v_{j+1}):i\in [r]_0,j\in\{0,\frac{s}{2} \}\big\}\subseteq E(C_r\square C_s)$, with cardinality $2r$ forms an edge geodesic transversal of $C_r\square C_s$. Thus, $gt_e(C_r\square C_s)=2r$ (refer Figure \ref{even}).\\
    Case (ii): $r\leq s$ and both $r,s$ are odd. By Theorem \ref{main}, $gt_e(C_r\square C_s)\geq min(3s,3r)=3r$ and Lemma \ref{6.3}, shows that the set $S''=\{(u_i,v_j)(u_i,v_{j+1}):i\in [r]_0,j\in\{0,\lfloor\frac{s}{2}\rfloor,s-1\}\big\}\subseteq E(C_r\square C_s)$, with cardinality $3r$ forms an edge geodesic transversal of $C_r\square C_s$. Thus, $gt_e(C_r\square C_s)=3r$ (refer Figure \ref{odd}).\\
    Case (iii): $r$ is even and $s$ is odd. Depending on whether $r\leq s$ or $s\leq r$ and by Theorem \ref{main}, we have $gt_e(C_r\square C_s)\geq min(2s,3r)$. Further Lemma \ref{6.4} shows the sets $S'=\{(u_i,v_j)(u_{i+1},v_j):i\in \{0,\frac{r}{2}\},j\in [s]_0\}\big\}\subseteq E(C_r\square C_s)$ and $S''=\{(u_i,v_j)(u_i,v_{j+1}):i\in [r]_0,j\in\{0,\lfloor\frac{s}{2}\rfloor,s-1 \}\big\}\subseteq E(C_r\square C_s)$ forms an edge geodesic transversal of $C_r\square C_s$ with cardinality $2s$ and $3r$ respectively. Thus $gt_e(C_r\square C_s)=min(2s,3r)$ (refer Figure \ref{even.odd}). This completes the proof. 
\end{proof}

\end{document}